\documentclass[11pt,a4paper]{article}
\usepackage[T1]{fontenc}
\usepackage{lmodern,amsmath,amssymb,amsthm,mathtools}
\usepackage[margin=26mm,top=23mm,bottom=24mm]{geometry}
\usepackage{microtype}
\usepackage{xcolor}
\usepackage[colorlinks=true,linkcolor=blue!42!black,citecolor=blue!42!black,urlcolor=blue!42!black]{hyperref}
\newtheorem{theorem}{Theorem}[section]
\newtheorem{lemma}[theorem]{Lemma}
\newtheorem{corollary}[theorem]{Corollary}
\newtheorem{problem}[theorem]{Problem}
\newcommand{\one}{\mathbf 1}
\newcommand{\Sr}{\mathbb S}
\newcommand{\tr}{\operatorname{tr}}
\newcommand{\diag}{\operatorname{diag}}
\newcommand{\R}{\mathbb R}
\newcommand{\T}{\mathsf T}
\hypersetup{pdftitle={The maximum k-th singular value of a graph},pdfauthor={Yong Lu}}
\title{\vspace{-9mm}\bfseries The maximum $k$-th singular value of a graph}
\author{Yong Lu\\[3pt]
\small School of Mathematics and Statistics, Jiangsu Normal University,\\[-1pt]
\small Xuzhou, Jiangsu 221116, China\\[2pt]
\small\texttt{luyong@jsnu.edu.cn}}
\date{}
\begin{document}
\maketitle
\vspace{-12mm}
\begin{abstract}
For a graph $G$ of order $n\ge k$, let $\sigma_k(G)$ be the $k$th
largest singular value of its adjacency matrix. Write $c_k^*$ for
the supremum of $\sigma_k(G)/n$ over all such graphs.
In 2015, Nikiforov asked whether there is a constant $C>0$ such
that $c_k^*>1/(2\sqrt{k+C})$ for every $k\ge3$.
We answer this question in the affirmative. We prove that
$c_k^*>1/\sqrt{4k-2}$ for every $k\ge3$ and
$$
 c_k^*=\frac{1}{2\sqrt{k-1}}\qquad\text{for every }k\ge17.
$$
For $r=k-1\ge16$, the maximum of $\sigma_k(G)$ over graphs of
order $n\ge k$ differs from $n/(2\sqrt r)$ by
$O_\varepsilon(r^{1/4}(\log\log r)^\varepsilon)$ uniformly in $n$
for every fixed $\varepsilon>0$. The difference is $O(1)$ whenever
$n\ge r+C_0r^{7/8}$ for an absolute constant $C_0>0$. Our construction uses symmetric sign
matrices with unequal weights. We also prove that for $r\ge64$
a symmetric sign matrix of rank $r$ with equal nonzero singular
values exists if and only if $r$ is even or a square. For even $r\ge64$
we construct such a matrix of order $O(r)$, which is best possible up
to a constant factor.
\end{abstract}



\section{Introduction}

All graphs are finite and simple.
For a graph $G$, write $V(G)$ and $E(G)$ for its vertex and edge
sets and $A(G)$ for its adjacency
matrix. The order of $G$ is $n=|V(G)|$. For a real symmetric matrix
$B$ of order $n$, write $\lambda_1(B)\ge\cdots\ge\lambda_n(B)$ for
its eigenvalues and $\sigma_1(B)\ge\cdots\ge\sigma_n(B)$ for its
singular values, that is, the absolute values of the eigenvalues
in nonincreasing order, counting multiplicities. We abbreviate
$\lambda_i(A(G))$ and $\sigma_i(A(G))$ to $\lambda_i(G)$ and
$\sigma_i(G)$, respectively.

In 1993, Hong~\cite{hong} asked for the best lower and upper bounds
on the $k$th eigenvalue of a graph of order $n$. Nikiforov~\cite{nik}
also studied the maximum of the $k$th singular value. The distinction
already matters for $k=3$. Tang~\cite{tang} proved the sharp bound
$\lambda_3(G)\le n/3-1$, which Sivashankar et al.~\cite{stw}
later included in a general bound for $\lambda_k(G)$. Yet by a construction of Nikiforov~\cite{nik},
we can make $\sigma_3(G)/n$ arbitrarily close to $1/(2\sqrt2)$.

For integers $n\ge k\ge1$, define
$$
 M_k(n)=\max_{|V(G)|=n}\sigma_k(G)
 \quad\text{and}\quad c_k^*=\sup_{n\ge k}\frac{M_k(n)}n .
$$
Nikiforov~\cite{nik} proved that
$c_k^*=\lim_{n\to\infty}M_k(n)/n$ and that for $k\ge3$,
$$
 \frac1{2\sqrt{k-1}+2}<c_k^*\le\frac1{2\sqrt{k-1}}.
$$
He attained the upper bound whenever $k-1$ is a square. For general
$k$, let $b=\lceil\sqrt{k-1}\rceil$. By monotonicity, we have
$c_k^*\ge c_{b^2+1}^*=1/(2b)$. In this argument one may have
$b^2-(k-1)$ of order $\sqrt k$. Nikiforov asked whether a constant
increase in the index would suffice.

\begin{problem}[Nikiforov~{\cite{nik}}]\label{prob}
Is there a constant $C>0$ such that $c_k^*>1/(2\sqrt{k+C})$
for every integer $k\ge3$?
\end{problem}

We prove that the inequality holds even with $C=-1/2$.

\begin{theorem}\label{main}
For every integer $k\ge3$, we have $c_k^*>1/\sqrt{4k-2}$.
Moreover, for every $k\ge17$,
$$
 c_k^*=\frac1{2\sqrt{k-1}}.
$$
\end{theorem}

The equality in Theorem~\ref{main} concerns a supremum. For example,
$c_{18}^*=1/(2\sqrt{17})$, but the difference
$n/(2\sqrt{17})-M_{18}(n)$ is bounded away from zero.
Set $r=k-1$. For each integer $r\ge1$, let $\delta_r$ be the
distance from $\sqrt r$ to the nearest integer of the same parity
as $r$. Thus
$\delta_r=\min\{|\sqrt r-j|:j\in\mathbb Z,\ j\equiv r\pmod2\}$.

\begin{theorem}\label{finite}
For all integers $n\ge r+1$ and $r\ge16$, we have
$$
 \frac{n\delta_r^2}{4r^{3/2}(n-r+1)}\le
 \frac{n}{2\sqrt r}-M_{r+1}(n)\le 2\sqrt r.
$$
For every fixed $\varepsilon>0$, the difference is
$O_\varepsilon(r^{1/4}(\log\log r)^\varepsilon)$ uniformly for $n\ge r+1$.
There is an absolute constant $C_0>0$ such that the difference is
$O(1)$ for all $n\ge r+C_0r^{7/8}$.

The lower bound in the display holds for all $r\ge1$. For any such
$r$, equality $M_{r+1}(n)=n/(2\sqrt r)$ is possible for some
$n\ge r+1$ if and only if $r$ is a square.
\end{theorem}

For fixed nonsquare $r\ge16$, the difference is bounded above and
below by positive constants independent of $n$. For growing $k$,
we obtain
$$
 M_k(n)\sim\frac{n}{2\sqrt{k-1}}\qquad(k\to\infty)
$$
uniformly over all $n\ge k$. In particular, the maximum of the
least singular value of a graph of order $n$ is asymptotic to
$\sqrt n/2$.

For continuous coordinatewise nondecreasing functions of finitely
many positive and negative eigenvalue magnitudes,
Lu~\cite{lu} proved that at least one maximizer can be represented
by a finite weighted matrix.
In particular, for fixed $k$ we have $M_k(n)=nc_k^*+O_k(1)$.
Indeed, list the $k$ largest positive eigenvalues of $A(G)/n$ and
the $k$ largest absolute values of its negative eigenvalues, padding
each list with zeros. The $k$th largest entry of the combined list
is $\sigma_k(G)/n$. As a function of the entries it is nondecreasing
in each coordinate, positively homogeneous of degree one and
Lipschitz in the maximum norm. Thus by Lu's
rounding argument we obtain an error of $O_k(1/n)$ after normalization.
In Theorem~\ref{finite} we control the error even when $k$ grows with $n$.

We next explain why it is useful to allow unequal weights.
A sign matrix has entries in $\{-1,1\}$. A sign matrix $S$ of
order $d$ is a Hadamard matrix if $SS^\T=dI_d$, where $S^\T$ is the
transpose of $S$ and $I_d$ is the identity matrix of order $d$.
We call such a $d$ a Hadamard order. Following
Nikiforov~\cite{nik}, denote by $\Sr_r$ the class of all symmetric
sign matrices of rank $r$ whose nonzero singular values are equal.
For a matrix of order $N$ in $\Sr_r$, the common value is $N/\sqrt r$.
By Nikiforov~\cite{fan}, these are precisely the symmetric sign
matrices attaining the bound $N\sqrt r$ on the Ky Fan $r$-norm,
the sum of the first $r$ singular values.

Nikiforov~\cite{nik} proved that $c_{r+1}^*=1/(2\sqrt r)$
if $\Sr_r$ is nonempty. Using a construction of
Kharaghani~\cite{khar}, he obtained matrices in $\Sr_r$ for every
square $r$ and every double of a square. He also obtained examples
from symmetric Hadamard matrices. On the other hand, he proved
that $\Sr_r$ is empty for every odd nonsquare $r$. Indeed, if a
matrix in $\Sr_r$ has order $N$ and $j$ positive eigenvalues, its
trace is $(2j-r)N/\sqrt r$, which must be an integer.
Thus for every odd nonsquare $r\ge17$ we obtain equality in
Theorem~\ref{main} although $\Sr_r$ is empty.

To obtain equality for these ranks, we assign a positive mass to
each index of a symmetric sign matrix $S$. If $D$ is the diagonal
matrix of the masses, we consider $D^{1/2}SD^{1/2}$. When its $r$
nonzero singular values are all one, the total mass is $\sqrt r$.
For $r>16$ we start with a kernel of mass $a$ and add a block of
mass $t$ to increase the rank by $2h$, where $h=at+t^2/2$. We represent the new diagonal
block and both rectangular blocks together by $h$ orthogonal pairs
of functions. Only eight pairs contribute to the new diagonal block,
for which we use a symmetric Hadamard matrix of order $16$.

When the masses are in rational proportions, we can return to an
unweighted matrix by repeating rows and columns. Nikiforov~\cite{nik,survey}
asked for which ranks such matrices exist. We determine all such
ranks in the range $r\ge64$.

\begin{theorem}\label{matrix}
Let $r\ge64$ be an integer. Then $\Sr_r$ is nonempty if and only if
$r$ is even or a square. For every even $r\ge64$, there is a matrix
in $\Sr_r$ of order $O(r)$ with zero row sums and exactly $r/2$
positive eigenvalues.
\end{theorem}

The order bound is best possible up to a constant factor, since
every matrix of rank $r$ has at least $r$ rows.
For example, $\Sr_{66}$ is nonempty. Products of squares, doubles
of squares and Hadamard orders cannot give this rank. Every Hadamard
order greater than two is divisible by four, so any such product
congruent to $2$ modulo $4$ is twice an odd square.

In Sections~\ref{sec:prep} and~\ref{sec:main} we prove
Theorems~\ref{main} and~\ref{finite}. In Section~\ref{sec:structure}
we describe graphs approaching the upper bound and give a finite
criterion for equality in Corollary~\ref{criterion}. In
Section~\ref{sec:matrix} we prove Theorem~\ref{matrix} by choosing
rational proportions for the parts.

\section{Weighted sign matrices and graphs}\label{sec:prep}

We first record the obstruction to equality for a finite graph.
We use $\|v\|$ for the Euclidean norm of a vector $v$.
For a real matrix $B=(b_{ij})$, write
$\|B\|_F=(\sum_{i,j}b_{ij}^2)^{1/2}$ for its Frobenius norm,
$\|B\|_{\rm op}=\max_{\|v\|=1}\|Bv\|$ for its operator norm and,
when $B$ is square, $\tr B=\sum_i b_{ii}$ for its trace.
We use $J_d$ for the all-ones matrix of order $d$ and omit the
subscript on $J_d$ and $I_d$ when the order is clear. We write
$\diag$ for a diagonal or block diagonal matrix with the indicated
entries or blocks.

\begin{lemma}\label{trace}
If $r\ge1$ and $G$ is a graph of order $n\ge r+1$, then
$$
 \sigma_{r+1}(G)\le\frac{n}{2\sqrt r}-\frac{n\delta_r^2}{4r^{3/2}(n-r+1)}.
$$
\end{lemma}
\begin{proof}
Let $B=2A(G)-J$, $s=\sigma_r(B)$ and $L=n/\sqrt r$.
By the rank-one perturbation inequality, $2\sigma_{r+1}(G)\le s$.
Since $rs^2\le\|B\|_F^2=n^2$, we have $s\le L$.
We may assume $s>0$ and $\delta_r>0$.

Choose signs $\tau_i$ so that $\tau_i\sigma_i(B)$, $1\le i\le r$,
are the $r$ eigenvalues of $B$ of largest absolute value, counting
multiplicities. Let $j=-\sum_{i=1}^r\tau_i$ and $m=n-r$.
For $|t|\le s$ we have $|\tau_i\sigma_i(B)-t|\ge|\tau_i s-t|$ for
$i\le r$. Since $\tr B=-n$, we obtain
$$
 n^2+2nt+nt^2=\|B-tI\|_F^2
 \ge\sum_{i=1}^r(\tau_i s-t)^2=rs^2+2jst+rt^2.
$$
As $j\equiv r\pmod2$, we have $|js-n|\ge\delta_r s-\sqrt r(L-s)$.
Take $|t|=\delta_r s/m\le s$ with $t(js-n)\ge0$. Then
$$
 mr(L^2-s^2)\ge 2\delta_r s|js-n|-\delta_r^2s^2
 \ge\delta_r^2s^2-2\delta_r\sqrt r\,s(L-s).
$$
Hence $\delta_r^2s^2\le(mr+\delta_r\sqrt r)(L^2-s^2)$, since
$2s(L-s)\le L^2-s^2$. Adding $\delta_r^2(L^2-s^2)$, we obtain
$$
 \delta_r^2 L^2\le (mr+\delta_r\sqrt r+\delta_r^2)(L^2-s^2)
 \le 2r(m+1)L(L-s).
$$
Indeed, $\delta_r\sqrt r+\delta_r^2\le\sqrt r+1\le r$ for $r\ge3$,
and for $r=2$ we use $\delta_2=2-\sqrt2$. Since $2\sigma_{r+1}(G)\le s$,
the result follows.
\end{proof}

We next describe the weighted matrices used for the lower bounds.
Let $\Omega$ be a finite set with positive weights $\mu_x$ of total
weight $L$. We call $\sum_{x\in X}\mu_x$ the mass of $X\subseteq\Omega$
and denote it by $\mu(X)$. For real functions on $\Omega$ we use
$\langle f,g\rangle=\sum_{x\in\Omega}\mu_x f(x)g(x)$ and
$\|f\|^2=\langle f,f\rangle$. Write $\one_X$ for the indicator
of $X$ and $\one$ for the constant function or vector of ones,
writing $\one_d$ when we specify the length $d$ of the vector.
A function $f$ has mean zero if $\langle f,\one\rangle=0$.
A kernel is a symmetric real function $W$ on $\Omega\times\Omega$.
We let it act on functions by
$$
 (Wf)(x)=\sum_{y\in\Omega}W(x,y)\mu_y f(y).
$$
Let $[W]=(W(x,y))_{x,y\in\Omega}$ and $D=\diag(\mu_x:x\in\Omega)$.
In the orthonormal basis of normalized point indicators the operator
has matrix $\widehat W=D^{1/2}[W]D^{1/2}$. By the eigenvalues,
singular values and rank of $W$ we mean those of $\widehat W$.
We call $W$ a sign kernel if $W(x,y)\in\{-1,1\}$ for all $x,y$,
and centered if $W\one=0$. Write $fg^\T$ for the function
$(x,y)\mapsto f(x)g(y)$. For a sign kernel of mass $L$ we have
$$
 \sum_i\sigma_i(W)^2=\|\widehat W\|_F^2
 =\sum_{x,y}\mu_x\mu_y W(x,y)^2=L^2.
$$

When we split a point into several points of the same total mass,
we copy its row and column. The operator on functions constant on
each group of copies is unchanged and vanishes on the orthogonal
complement. Thus we preserve all nonzero eigenvalues.
In particular, we may add independent coordinates to a finite set,
using their probabilities to split the masses. A sign function takes values in
$\{-1,1\}$. To center a sign kernel, we follow Nikiforov~\cite{nik}
and adjoin a uniform sign, taking each value with probability $1/2$.
Define the new kernel by
\begin{equation}\label{center}
 W'((x,\xi),(y,\xi'))=\xi\xi'W(x,y).
\end{equation}
Indeed, $W'$ acts as $W$ on functions of the form $\xi f(x)$ and
vanishes on functions independent of $\xi$. Thus we preserve the
nonzero eigenvalues and the diagonal signs.

We adapt the rounding argument of Lu~\cite{lu} to singular values,
keeping track of the number of vertices needed for a prescribed
lower bound.

\begin{lemma}\label{round}
Let $W$ be a centered sign kernel on $m$ points of total mass $L\ge1$
with $\sigma_r(W)\ge1$. Then $c_{r+1}^*\ge1/(2L)$ and, for $n\ge r+1$,
$$
 M_{r+1}(n)\ge\frac{n-m+1}{2L}-1.
$$
We may replace $(n-m+1)/L$ by any $\gamma>0$ for which
$\sum_x\lceil\gamma\mu_x\rceil\le n$.
\end{lemma}
\begin{proof}
Let $B=(\one\one^\T+W)/2$. On the constants $B$ has eigenvalue $L/2$,
and on their orthogonal complement it acts as $W/2$.
Hence $\sigma_{r+1}(\widehat B)\ge1/2$.

Given an admissible $\gamma$, choose integers $n_x\ge\gamma\mu_x$
with sum $n$. Replace each point $x$ by a class of $n_x$ vertices,
copying the entries of $B$ on all pairs of classes, including the
diagonal. On the normalized class indicators the resulting matrix
acts as $\Lambda\widehat B\Lambda$, where
$\Lambda=\diag(\sqrt{n_x/\mu_x}:x\in\Omega)$, and it vanishes on
their orthogonal complement. Since $\|\Lambda^{-1}\|_{\rm op}\le1/\sqrt\gamma$,
by the singular value inequality for products we have
$$
 \tfrac12\le\sigma_{r+1}(\widehat B)
 \le\|\Lambda^{-1}\|_{\rm op}^2\,\sigma_{r+1}(\Lambda\widehat B\Lambda).
$$
Deleting the diagonal changes each singular value by at most one.
Thus $M_{r+1}(n)\ge\gamma/2-1$.

For $n\ge m$, take $\gamma=(n-m+1)/L$ since
$\sum_x\lceil\gamma\mu_x\rceil<\gamma L+m=n+1$.
For $n<m$ the displayed bound is trivial. Dividing by $n$ and
letting $n\to\infty$ proves the assertion about $c_{r+1}^*$.
\end{proof}

If all $\mu_x/L$ are rational, choose $N$ so that $n_x=N\mu_x/L$
is an integer for every $x$. When we copy the entries of $W$ itself,
we multiply its nonzero eigenvalues by $N/L$. In particular, if
$L=\sqrt r$ and all $r$ nonzero singular values of $W$ are one, we
obtain a matrix in $\Sr_r$. If $W$ is centered, all row sums of this
matrix are zero.

\section{Proofs of Theorems~\ref{main} and~\ref{finite}}\label{sec:main}

For matrices $P=(p_{ij})$ and $Q$, the Kronecker product
$P\otimes Q$ has $(i,j)$-block $p_{ij}Q$.
Let $H_2=\left(\begin{smallmatrix}1&1\\1&-1\end{smallmatrix}\right)$
and $H_d=H_2^{\otimes\ell}$ for $d=2^\ell$, with $H_1=(1)$. The columns of $H_d$
form an orthonormal basis of sign functions for the uniform probability measure
on $d$ points. One is constant and all others have mean zero.
We first construct kernels of rank $b^2$ and $2b^2$ with few points.

\begin{lemma}\label{square}
For $s=b^2$ or $s=2b^2$, where $b$ is a positive integer, there is
a centered sign kernel of mass $\sqrt s$ on at most $2s$ equally
weighted points with exactly $s$ nonzero singular values, all equal
to one. For $s=2b^2$ we may require that half of its nonzero
eigenvalues are positive.
\end{lemma}
\begin{proof}
Following Nikiforov~\cite{nik}, choose $b$ nonconstant columns
$a_0,\ldots,a_{b-1}$ of $H_d$, where $d$ is the least power of two
greater than $b$. Let $S$ have $(i,j)$-block $-a_{i+j}a_{i+j}^\T$,
taking indices modulo $b$. Then $S$ is symmetric with zero row sums.
For the standard basis $e_0,\ldots,e_{b-1}$ of $\R^b$ we have
$S(e_j\otimes a_i)=-d\,e_{i-j}\otimes a_i$.
Since $S$ vanishes on the orthogonal complement of these $b^2$
orthogonal vectors, it has rank $b^2$ and all its nonzero singular
values are $d$. Giving each point mass $1/d$ proves the assertion
for $s=b^2$, since $bd\le2b^2$. For $s=2b^2$ take the Kronecker
product with $H_2$ on two points of mass $1/\sqrt2$ each. The latter
operator has eigenvalues $1$ and $-1$.
\end{proof}

In this construction we may use any $b$ pairwise orthogonal sign
vectors of length $d$ perpendicular to $\one_d$. The point counts are
then $bd$ and $2bd$, respectively. We use this observation in
Lemma~\ref{middle}.

To add $h$ pairs of eigenvalues $1,-1$, we need a subspace of half
the dimension on which the bilinear form of a symmetric Hadamard
matrix vanishes. We use one basis here and another in
Section~\ref{sec:matrix}.

\begin{lemma}\label{had}
There exist a symmetric Hadamard matrix $M$ of order $16$ and an
$8\times16$ sign matrix $U$ such that
$$
 UU^\T=16I_8,\qquad UMU^\T=0.
$$
Moreover, there is a partition of the $16$ coordinates into two
sets of size eight such that the row space of $U$ has an orthogonal
basis consisting of four vectors supported on each set, with all
nonzero entries equal to $1$ or $-1$.
\end{lemma}
\begin{proof}
Define
$$
 E_2=\begin{pmatrix}0&1\\1&0\end{pmatrix},\quad
 F_2=\begin{pmatrix}1&0\\0&-1\end{pmatrix},\quad
 R_2=\begin{pmatrix}0&1\\-1&0\end{pmatrix},\quad
 F_4=\diag(1,1,1,-1).
$$
Let $H'_4=H_4 F_4 H_4/2$. If $\zeta$ is the last column of $H_4$,
then $H'_4=2I_4-\zeta\zeta^\T$, so $H'_4$ is a sign matrix with $(H'_4)^2=4I_4$.
Let $H'_8=H'_4\otimes H_2$ and $R=\diag(R_2\otimes I_2,E_2\otimes R_2)$.
Take $M=H_2\otimes H'_8$ and $U=(H_8\ \ RH_8)$. Since $R$ is a
signed permutation matrix with $R^\T=-R$, we obtain a sign matrix
$U$ with $UU^\T=16I_8$. Also, $M$ is symmetric and $M^2=16I_{16}$.

Since $H_4 H'_4 H_4=8F_4$, we have
$\Psi=H_8 H'_8 H_8^\T=16(F_4\otimes H_2)$.
The first block of $R$ commutes with $I_2\otimes H_2$. The second
commutes with $F_2\otimes H_2$, since $E_2F_2=-F_2E_2$ and
$R_2H_2=-H_2R_2$. Hence $R\Psi=\Psi R$ and
$$
 UMU^\T=\Psi+\Psi R^\T+R\Psi-R\Psi R^\T=0.
$$
For the partition, let $F_8=I_2\otimes F_2\otimes F_2$ and
$E_8=I_2\otimes E_2\otimes E_2$. Since $H_2F_2=E_2H_2$ and
$R_2E_2=-E_2R_2$, we have $H_8F_8=E_8H_8$ and $RE_8=-E_8R$.
Thus $U\diag(F_8,-F_8)=E_8U$. The permutation $E_8$ interchanges
four disjoint pairs of rows. For each pair take half the sum and
half the difference. The resulting vectors are mutually orthogonal
and supported on the two sign classes of $\diag(F_8,-F_8)$.
\end{proof}

On $16$ equally weighted points of total mass $t$, the operator
defined by $M$ has matrix $tM/16$ in the normalized point basis.
Let $u_1,\ldots,u_8$ be any orthonormal basis of the row space of
$U$ for this measure. For $1\le i\le8$, let $v_i=Mu_i/4$, where
we use ordinary matrix multiplication. By Lemma~\ref{had}, we have $\langle u_i,v_j\rangle=0$ for all
$i,j$. Since $M/4$ is orthogonal, the $u_i$ and $v_i$ together form
an orthonormal basis. In this basis the operator $tM/16$ interchanges
$u_i$ and $v_i$ up to the factor $t/4$. Thus we have
\begin{equation}\label{pair}
 M=\frac t4\sum_{i=1}^8(u_i v_i^\T+v_i u_i^\T)
\end{equation}
as an identity of entries, since the weight $t/16$ occurs on both
sides of the operator identity. If we divide the rows of $U$ by $\sqrt t$,
each $u_i$ has absolute value $1/\sqrt t$ everywhere. We do not
require this property of the $v_i$.

\begin{lemma}\label{extend}
Let $W_0$ be a centered sign kernel on $m$ points of total mass
$a>0$. If $0<t\le4$ and $h=at+t^2/2$ is an integer at least $8$,
there is a centered sign kernel of mass $a+t$ on fewer than
$2m+4h+16$ points whose nonzero eigenvalues are those of $W_0$
together with $h$ copies each of $1$ and $-1$.
\end{lemma}
\begin{proof}
Let $\Omega_0$ be the set on which $W_0$ is defined. Take a disjoint set
$\Omega_1$ of mass $t$ consisting of $16$ equally weighted points and use
the basis in \eqref{pair} obtained from the rows of $U$. We first
split the points of $\Omega_1$ to make the functions have mean zero and
to provide $h-8$ further orthonormal functions of constant absolute
value.

Let $d_*$ be the least power of two at least $(h+9)/16$. Then $d_*\ge2$.
Adjoin a uniform coordinate $\omega$ on $d_*$ points to $\Omega_1$ and choose a
nonconstant column $\chi$ of $H_{d_*}$. Replace
$u_i(x)$ and $v_i(x)$ by $u_i(x)\chi(\omega)$ and $v_i(x)\chi(\omega)$,
respectively, keeping the same notation for the new functions.
They are orthonormal and have mean zero. By \eqref{pair}, with
these new functions we represent the sign kernel
$$
 W'_M((x,\omega),(y,\omega'))=\chi(\omega)\chi(\omega')M_{xy}.
$$
The sixteen functions span all functions of the form $f(x)\chi(\omega)$.
Take products $\phi(x)\psi(\omega)$ from the columns of $H_{16}$
and $H_{d_*}$, with $\psi\ne\chi$, and omit the constant product. We have
$16(d_*-1)-1\ge h-8$ choices. Divide any $h-8$ of them by $\sqrt t$
to obtain $u_9,\ldots,u_h$. Thus the $u_i$ and the first eight $v_i$
are orthonormal, all have mean zero, and $|u_i|=1/\sqrt t$ on $\Omega_1$.

Let $\alpha_i=t/4$ for $1\le i\le8$ and $\alpha_i=0$ for $8<i\le h$.
Partition $\Omega_0$ into sets $P_1,\ldots,P_h$ of masses
$$
 \mu(P_i)=\frac{1-\alpha_i^2}{t}.
$$
Indeed, the sum of the prescribed masses is $(h-t^2/2)/t=a$.
Empty sets are allowed. We can obtain the partition by placing
the original point masses consecutively in an interval and splitting
at the partition points, which uses at most $m+h-1$ points.
At each split we copy the corresponding row and column of $W_0$.

Adjoin a uniform sign $\epsilon$ to $\Omega_0$, independent of all its
previous coordinates. Define $z_i=\sqrt t\,\epsilon\one_{P_i}$ on $\Omega_0$.
The two copies of each point have equal mass and opposite signs.
Since $W_0$ ignores the new coordinate, both the mean of $z_i$
and $W_0z_i$ vanish. By symmetry, each $z_i$ is orthogonal to the
range of $W_0$. The $z_i$ have disjoint supports and
$\|z_i\|^2=t\mu(P_i)=1-\alpha_i^2$.
Extend all functions by zero off their respective sets. Define
$$
 f_i=z_i+\alpha_i v_i\quad(1\le i\le8),\qquad
 f_i=z_i\quad(8<i\le h).
$$
When $t=4$ the first eight $P_i$ are empty and $f_i=v_i$ for
$1\le i\le8$. In all cases, the $z_i$ have disjoint supports in
$\Omega_0$, whereas the $u_i$ and $v_i$ are supported in $\Omega_1$.
Hence $\langle u_i,f_j\rangle=0$ for all $i,j$, and the $f_i$ are
pairwise orthogonal with $\|f_i\|^2=\|z_i\|^2+\alpha_i^2=1$.
Extend $W_0$ by zero outside $\Omega_0\times\Omega_0$. All $2h$
functions $u_i,f_i$ are orthogonal to its range.
Consider the kernel
\begin{equation}\label{extension}
 W=W_0+\sum_{i=1}^h (u_i f_i^\T+f_i u_i^\T).
\end{equation}
On $\Omega_0\times \Omega_0$ we have $W=W_0$, and on $\Omega_1\times \Omega_1$ we have
$W=W'_M$ by \eqref{pair} and the choice of the $\alpha_i$. For $x\in P_i$
and $y\in \Omega_1$ we have $W(x,y)=\sqrt t\,\epsilon(x)u_i(y)\in\{-1,1\}$.
Hence $W$ is a sign kernel. All functions in the sum have mean zero,
so $W$ is centered. On the range of $W_0$ it acts as $W_0$, and on
each of the $h$ new two-dimensional spaces it interchanges $u_i$
and $f_i$. It vanishes on the orthogonal complement of these spaces
and the range of $W_0$. By the choice of $d_*$, we have
$16d_*<2(h+9)$. Thus we have used at most
$2(m+h-1)+16d_*<2m+4h+16$ points.
\end{proof}

In \eqref{extension} the components of the $f_i$ on $\Omega_1$ account for
$\sum_i\alpha_i^2=t^2/2$. Thus we can fill the diagonal block on $\Omega_1$
without using any further eigenvalues. We now choose $a$ and $t$
so that $a^2+2h=(a+t)^2$ is the prescribed rank.

\begin{lemma}\label{allr}
For every integer $r\ge16$ there is a centered sign kernel of mass
$\sqrt r$ on at most $4r-2\sqrt r$ points with exactly $r$ nonzero
singular values, all equal to one. For even $r$ we may require
that exactly $r/2$ eigenvalues are positive.
\end{lemma}
\begin{proof}
For $r=16$ take $t=4$ in \eqref{pair}, so each point has mass $1/4$.
We have eight eigenvalues of each sign, all of
absolute value one. By \eqref{center} we obtain a centered kernel
on $32$ points.

Let $r>16$. For odd $r$ take the least positive odd integer $a$ at
least $\sqrt r-4$. For even $r$ take
$a=\sqrt2\lceil(\sqrt r-4)/\sqrt2\rceil$.
Let $t=\sqrt r-a$ and $h=(r-a^2)/2$. In either case $2<t\le4$
and $h$ is an integer. Since $t\le4<\sqrt r$, we have
$$
 h=at+\frac{t^2}{2}=\sqrt r\,t-\frac{t^2}{2}>2\sqrt r-2.
$$
Thus $h\ge8$ for $r\ge21$. For $r=17,18,19,20$ we have
$h=8,8,9,9$, respectively.

By Lemma~\ref{square} with $s=a^2$, we may start with a centered
kernel of mass $a$ on at most $2a^2$ points. By Lemma~\ref{extend}
we obtain a kernel of mass $\sqrt r$ with the required spectrum.
For even $r$ we have $a^2/2+h=r/2$ positive eigenvalues. Since $\sqrt r>4$,
the number of points is less than
\begin{equation*}
 4a^2+4h+16=4r-4h+16<4r-8\sqrt r+24<4r-2\sqrt r .\qedhere
\end{equation*}
\end{proof}

\begin{proof}[Proof of Theorem~\ref{main}]
Write $r=k-1$. By Lemmas~\ref{round} and~\ref{allr}, for $r\ge16$
we have $c_{r+1}^*\ge1/(2\sqrt r)$. Together with Lemma~\ref{trace}
this proves equality.

For $2\le r\le15$, by \eqref{center} and Lemma~\ref{round}, it suffices
to construct a sign kernel $W_r$ of mass $x_r$ with
$\sigma_r(W_r)\ge1$ and $x_r^2<r+1/2$.
For $r=2,4,8,9$ take $W_r$ from Lemma~\ref{square}.
For $r=12$ use a symmetric Hadamard matrix of order $12$ from
Paley's construction~\cite{paley} with prime $5$, giving each
point mass $1/\sqrt{12}$. In these cases $x_r^2=r$.

For $r=3,7,11,15$ let $m=r+1$ and $\beta=\sqrt m$. Take a symmetric
Hadamard matrix of order $m$ (use $H_m$ for $m\ne12$), negating
it if necessary, and write it as
$\left(\begin{smallmatrix}1&b^\T\\b&B\end{smallmatrix}\right)$.
Change its upper left entry to $-1$. Give the first point mass $t/\beta$ and
each other point mass $1/\beta$, where $t=\beta/(\beta+2)$. Since $Bb=-b$
and $B^2=mI_r-bb^\T$, the weighted matrix has $m-2$ singular
values equal to one on $\{0\}\times b^\perp$. On the complementary
space with orthonormal basis $(1,0)$ and $(0,b/\sqrt r)$ it acts as
$$
 \frac1\beta\begin{pmatrix}-t&\sqrt{rt}\\ \sqrt{rt}&-1\end{pmatrix}.
$$
Since $(\beta-t)(\beta-1)=rt$, the eigenvalues are $-1$ and
$z_r=1-(1+t)/\beta=1-1/\beta-1/(\beta+2)$. Thus $1/4\le z_r\le7/12$
as $2\le\beta\le4$. The kernel $W_r$ has $r$ singular values
equal to one, so $x_r^2=r+z_r^2<r+1/2$.

For $r=5,6,10,13,14$ let $s=r-2$, so $s=3,4,8,11,12$, respectively.
Take $W_s$ and the constant kernel of value one on a set of mass
$1/x_s$ as diagonal blocks. Adjoin a uniform sign to each set,
say $\xi$ and $\eta$, keeping the diagonal blocks unchanged.
Extend both signs by zero and add $\xi\eta^\T+\eta\xi^\T$ to the
block diagonal kernel to obtain $W_r$. The two signs are orthogonal
to both diagonal ranges and have norms $\sqrt{x_s}$ and $1/\sqrt{x_s}$.
Hence $W_r$ interchanges the normalized signs, adding eigenvalues
$1,-1$ while preserving the nonzero eigenvalues of both blocks.
Thus $\sigma_r(W_r)\ge1$ and
$x_r^2-r=(x_s+1/x_s)^2-r=x_s^2-s+1/x_s^2$.
This excess is $1/s$ for $s=4,8,12$, at most $1/16+1/3$ for $s=3$
since $z_3=1/4$, and at most $49/144+1/11$ for $s=11$.
In each case it is less than $1/2$.
\end{proof}

This answers Problem~\ref{prob} since $4k-2<4(k+C)$ for every $C>0$.
We turn to Theorem~\ref{finite}.

By the symmetric construction of Kolpakov~\cite{kol}, for every
sufficiently large odd integer $u$
there is a symmetric Hadamard matrix of order $2^e u$ with
$e\le 2^{O(3^{\log^* u})}$, where $\log^* u$ counts
the iterations of the binary logarithm needed to reach two or less.
For each fixed $\varepsilon>0$ we obtain symmetric Hadamard orders
within $O_\varepsilon((\log\log x)^\varepsilon)$ on either side of every large $x$.
Indeed, let $v$ be the fourth iterate of the binary logarithm at $u$.
Then $3^{\log^*u}=81\cdot3^{\log^*v}=o(v)$, since
$\log^*v\le2+\log_2\log_2 v$ for large $v$. Consequently
$e\le 2^{o(v)}=o(\log_2\log_2\log_2 u)$, so
$2^e=(\log\log u)^{o(1)}$.
Choose a power of two $w$ in
$[(\log\log x)^\varepsilon,2(\log\log x)^\varepsilon)$ and take
the odd multiples $wu$ immediately below and above $x$.
In each case $u\sim x/w$, so $2^e\le w$. Taking the Kronecker
product with $H_{w/2^e}$ gives order $wu$ with $|wu-x|\le2w$.

By Young~\cite{young}, for every positive multiple $d$ of four
there are at least $d-C_1d^{3/4}$ pairwise orthogonal sign vectors
of length $d$, where $C_1$ is an absolute constant.

\begin{lemma}\label{middle}
For sufficiently large $r$ and $n\ge r+r^{2/3}$, we have
$M_{r+1}(n)\ge n/(2\sqrt r)-O(\log\log r)$.
For some absolute constant $C_0>0$, the error is $O(1)$ whenever
$n\ge r+C_0r^{7/8}$.
\end{lemma}
\begin{proof}
Suppose first that $r+r^{2/3}\le n<2r$. Let
$b=\lceil\sqrt{r/2}\rceil$ and $x=n/(2b)$. Since $0\le2b^2-r<4b$,
we have
$$
 x-b=\frac{n-r}{2b}-\frac{2b^2-r}{2b}>\frac{n-r}{2\sqrt r}-2.
$$
Thus $x-b>r^{1/6}/2-2$, so we may take a Hadamard order $d>b$ with
$0\le x-d=O(\log\log r)$. We obtain $b+1$ orthogonal sign vectors
of length $d$.

If $n-r\ge C_0r^{7/8}$ with $C_0$ sufficiently large, then
$x-b>C_0r^{3/8}/2-2\ge C_1x^{3/4}+5$, since $x\le\sqrt{2r}$.
We can then take $d=4\lfloor x/4\rfloor$ instead. Indeed,
$d-C_1d^{3/4}\ge b+1$, so we have the required vectors by Young's result.

Multiply the vectors coordinatewise by the first one. The other
$b$ vectors are now perpendicular to $\one_d$. Using them in
Lemma~\ref{square} for $s=2b^2$ we obtain $2bd\le n$ points
of mass $1/(\sqrt2\,d)$. Since $2b^2\ge r$, by Lemma~\ref{round}
with $\gamma=\sqrt2\,d$ we have
$$
 M_{r+1}(n)\ge\frac{d}{\sqrt2}-1
 =\frac{n}{2\sqrt r}-\frac{x-d}{\sqrt2}-O(1),
$$
where we used $n<2r$ and $0\le\sqrt2\,b-\sqrt r<\sqrt2$.

For $n\ge2r$ we use a kernel of rank exactly $r$.
Take $a,t,h$ as in Lemma~\ref{allr}. Write $a=cb$ with $b$ an
integer and $c=1$ or $\sqrt2$ according as $r$ is odd or even.
Take $m$ to be the largest multiple of four with
\begin{equation}\label{budget}
 4cm\sqrt r+6h+14\le n .
\end{equation}
Since $h\le4\sqrt r$ and $\sqrt r\ge cb$, we have $m\ge b/2-O(1)$.
By Young's result, take $s\ge m-C_1m^{3/4}$ orthogonal sign columns
of length $m$ and form a matrix $F$ with these columns. Normalize
its rows so that the first column is $\one_m$.
Fix a nonconstant column $\chi$ of $H_4$. In $F\otimes H_4$ discard
the constant column and all columns with second factor $\chi$.
For large $r$ we have $s\ge3m/4$, so $3s-1\ge9b/8-O(1)\ge b$
columns remain. Use any $b$ of them in the construction of
Lemma~\ref{square} with $d=4m$ to obtain a centered kernel $W_0$
of rank $a^2$ on $c^2bd$ points of mass $1/(cd)$.

Group the points in fours by varying only the row of $H_4$.
On each group every row of $[W_0]$ restricts, up to sign, to a column
of $H_4$ different from $\chi$. Thus $\chi$ on the group, extended
by zero, has mean zero and lies in the null space of $W_0$.
To form the parts $P_i$ in Lemma~\ref{extend}, arrange the groups
consecutively. Whenever a cut divides a group, split its four points
in the same proportion, copying the rows and columns.
Both cancellations persist on each piece, since we scale all four
masses by the same factor. Taking $z_i$ equal to $\sqrt t$ times
these signs on $P_i$ and zero elsewhere, we have $W_0z_i=0$,
$\|z_i\|^2=t\mu(P_i)$ and disjoint supports. Thus we can use
\eqref{extension} without adding a sign coordinate on the old part.

Set $\gamma=cd$. Each old point now has mass at most $1/\gamma$
and each cut adds at most four points. Thus the sum of the ceilings
in Lemma~\ref{round} is at most $\gamma a+4(h-1)$ on the old part
and at most $\gamma t+2h+18$ on the new part, since $16d_*<2h+18$.
Thus the total is at most $\gamma\sqrt r+6h+14\le n$ by \eqref{budget}.
By maximality of $m$,
$0\le n/\sqrt r-\gamma<16c+(6h+14)/\sqrt r=O(1)$.
Now apply Lemma~\ref{round}.
\end{proof}

For $n$ close to $r$, we estimate the least singular value by
rounding a symmetric orthogonal matrix that fixes the constant vector.

\begin{lemma}\label{last}
For every fixed $\varepsilon>0$ and all sufficiently large $n$,
we have $M_n(n)\ge\sqrt n/2-O_\varepsilon(n^{1/4}(\log\log n)^\varepsilon)$.
\end{lemma}
\begin{proof}
Choose a symmetric Hadamard matrix of order $N$ with
$n<N\le n+O_\varepsilon((\log\log n)^{2\varepsilon})$ and divide it by $\sqrt N$.
By negating the resulting matrix $R$ if necessary and conjugating
by a diagonal matrix with diagonal entries in $\{-1,1\}$, make
its last column constant and positive.
Let $\ell=N-n$ and write
$$
 R=\begin{pmatrix}T&Y\\Y^\T&E\end{pmatrix},
 \qquad T\ \text{of order }n .
$$
Since $\|E\|_{\rm op}\le\ell/\sqrt N=o(1)$, we have
$\|(I_\ell-E)^{-1}\|_{\rm op}\le2$. By the orthogonalization formula of
Alexeev et al.~\cite{ajm}, $P=T+Y(I_\ell-E)^{-1}Y^\T$ is orthogonal.
It is also symmetric. By $TY=-YE$ and
$Y^\T Y=I_\ell-E^2$, we have $PY=-YE+Y(I_\ell+E)=Y$.
Since the last column of $Y$ is $\one_n/\sqrt N$, we obtain
$P\one_n=\one_n$. Each row of $Y$ has norm $\sqrt{\ell/N}$,
so each entry of $P-T$ has absolute value at most $2\ell/N$.

Let $\eta=2\ell/\sqrt N$. The entries of $\sqrt N P$ have absolute
values in $[1-\eta,1+\eta]$. Choose the upper triangular entries
of a symmetric sign matrix $S$, including the diagonal, independently
so that the expectation is $\mathbb E S=\sqrt N P/(1+\eta)$.
Each entry has variance at most $1-(1-\eta)^2/(1+\eta)^2\le4\eta$.

Let $S'$ be an independent copy of $S$. On and above the diagonal
the entries of $S-S'$ are independent, symmetrically distributed
and bounded by two in absolute value. The sum of the variances in
each row is at most $8n\eta$. By Jensen's inequality conditional on
$S$ and the norm bound of Bandeira and van Handel~\cite{bvh}, we obtain
$$
 \mathbb E\|S-\mathbb E S\|_{\rm op}\le
 \mathbb E\|S-S'\|_{\rm op}=O\big(\sqrt{n\eta}+\sqrt{\log n}\big).
$$
Since $\|\mathbb E S-\sqrt N P\|_{\rm op}\le\sqrt N\,\eta=2\ell$
and $n\eta\le2\ell\sqrt n$, we may choose $S$ with
$\|S-\sqrt N P\|_{\rm op}=O_\varepsilon(n^{1/4}(\log\log n)^\varepsilon)$.

On the constants $(J_n+\sqrt N P)/2$ has eigenvalue $(n+\sqrt N)/2$.
On their orthogonal complement all its singular values equal $\sqrt N/2$.
Replacing $\sqrt N P$ by $S$ and setting the diagonal to zero, we
obtain an adjacency matrix. The least singular value drops by
at most $\|S-\sqrt N P\|_{\rm op}/2+1$, as required.
\end{proof}

\begin{proof}[Proof of Theorem~\ref{finite}]
By Lemma~\ref{trace} we have the lower bound on the difference.
It is positive for nonsquare $r$. For $r=1$ take a balanced complete bipartite
graph. For larger squares Nikiforov~\cite{nik} proved equality in
$M_{r+1}(n)\le n/(2\sqrt r)$ for infinitely many $n$.

For $r\ge16$, the kernel in Lemma~\ref{allr} has $m\le4r-2\sqrt r$
points. By Lemma~\ref{round},
$$
 \frac n{2\sqrt r}-M_{r+1}(n)\le\frac{m-1}{2\sqrt r}+1\le2\sqrt r .
$$
This suffices for bounded $r$. For large $r$ and $n\ge r+r^{2/3}$,
we obtain both error estimates by Lemma~\ref{middle}.
In the remaining range $r<n<r+r^{2/3}$,
we have $n/\sqrt r-\sqrt n=O(r^{1/6})$. By Lemma~\ref{last},
$M_{r+1}(n)\ge M_n(n)\ge\sqrt n/2-O_\varepsilon(n^{1/4}(\log\log n)^\varepsilon)$.
\end{proof}

\section{The structure of graphs approaching the bound}\label{sec:structure}

By Lemma~\ref{round}, a centered sign kernel of mass $\sqrt r$ with
$r$ singular values equal to one suffices for $c_{r+1}^*=1/(2\sqrt r)$.
We now prove the converse and describe the sequences of graphs for
which this bound is approached.

For a symmetric sign matrix $S$ of order $m$ and a partition of the vertex set
into $m$ classes, join distinct vertices in classes $i,j$ if and only
if $S_{ij}=1$. Thus the diagonal of $S$ specifies which classes induce
cliques. We call the resulting graph a blow-up of $(J+S)/2$.

\begin{theorem}\label{structure}
Fix $r\ge1$. Suppose that each $G_n$ has order $n$ and
$\sigma_{r+1}(G_n)/n\to1/(2\sqrt r)$. There is a subsequence, a
symmetric sign matrix $S$ of order $m=O(2^{r/2})$ and positive numbers
$\pi_1,\ldots,\pi_m$ of sum one with the following properties.
\begin{enumerate}
\item[\rm (i)] On the probability space with weights $\pi_i$, the
kernel $W$ with $[W]=S$ is centered and has exactly $r$ nonzero
singular values, all equal to $1/\sqrt r$.
\item[\rm (ii)] Along the subsequence one can change $o(n^2)$ edges
of $G_n$ to obtain a blow-up of $(J+S)/2$ with class sizes
$(\pi_i+o(1))n$.
\end{enumerate}
Conversely, if {\rm (i)} holds and {\rm (ii)} holds along a sequence,
then $\sigma_{r+1}(G_n)/n\to1/(2\sqrt r)$ along that sequence.
\end{theorem}

\begin{proof}
Write $A_n=A(G_n)$, $B_n=2A_n-J$ and $T_n=B_n/n$. As in
Lemma~\ref{trace}, $\sigma_r(T_n)\ge2\sigma_{r+1}(G_n)/n$.
Since $\|T_n\|_F=1$, the first $r$ singular values of $T_n$ tend to
$1/\sqrt r$ and the sum of the squares of the remaining ones tends
to zero.

Let $u=\one/\sqrt n$ and $\rho_n=2|E(G_n)|/n^2$. Since $\lambda_1(G_n)=\sigma_1(G_n)\ge n\rho_n$ and
$\sum_j\sigma_j(G_n)^2=n^2\rho_n$, we have
$$
 r\frac{\sigma_{r+1}(G_n)^2}{n^2}
 \le \rho_n-\frac{\lambda_1(G_n)^2}{n^2}
 \le \rho_n-\rho_n^2\le\frac14 .
$$
It follows that $\rho_n\to1/2$ and $\lambda_1(G_n)/n\to1/2$.
In particular,
$\|T_nu\|^2\le4\lambda_1(G_n)^2/n^2-4\rho_n+1=o(1)$.

Choose orthonormal eigenvectors $\varphi_1,\ldots,\varphi_r$ of $T_n$ corresponding
to the eigenvalues $\theta_1,\ldots,\theta_r$ of largest absolute
value, ordered so that $|\theta_1|\ge\cdots\ge|\theta_r|$.
Passing to a subsequence, assume that their signs are fixed.
Let $\Sigma$ be the diagonal matrix of these signs. Assign to vertex $i$
the vector $x_i=\sqrt n(\varphi_1(i),\ldots,\varphi_r(i))^\T$. Each row of $T_n$
has norm $1/\sqrt n$. By the eigenvector equation,
$\sqrt n|\varphi_j(i)|\le1/|\theta_j|$, so all these vectors lie in a fixed
compact set for large $n$. Moreover,
$$
 \frac1n\sum_i x_ix_i^\T=I_r,\qquad
 \frac1n\sum_i x_i=o(1),
$$
where the second assertion follows from
$\theta_j\langle u,\varphi_j\rangle=\langle T_nu,\varphi_j\rangle$.

Write $\nu_n$ for the probability measure assigning mass $1/n$ to
each $x_i$, with repetitions counted. By compactness, we may pass to
a further subsequence on which $\nu_n$ converges weakly to a
probability measure $\nu$, that is, the integrals of every continuous
function on this compact set converge to its integral against $\nu$.
Let $K(x,y)=x^\T \Sigma y/\sqrt r$. By the convergence of the singular
values of $T_n$,
\begin{equation}\label{approx}
 \frac1{n^2}\sum_{i,j}|B_n(i,j)-K(x_i,x_j)|^2=o(1).
\end{equation}
Indeed, the left side is
$\|T_n-\sum_{j=1}^r \Sigma_{jj}\varphi_j\varphi_j^\T/\sqrt r\|_F^2$.
Since the entries of $B_n$ are signs, by \eqref{approx} we have
$$
 \int (|K(x,y)|-1)^2\,d\nu(x)\,d\nu(y)
 =\lim_{n\to\infty}\int (|K(x,y)|-1)^2\,d\nu_n(x)\,d\nu_n(y)=0.
$$
By continuity, $K(x,y)\in\{-1,1\}$ for all $x,y$ in the support
of $\nu$, the set of points whose every neighborhood has positive
$\nu$-measure.

We have $\int xx^\T\,d\nu(x)=I_r$, so the support contains $r$
linearly independent vectors $y_1,\ldots,y_r$. Each point $x$ of the
support is determined by the $r$ signs $K(x,y_j)$. Hence the support
has at most $2^r$ points. List them as $y_1,\ldots,y_m$, keeping
these first $r$ vectors, and let $\pi_i=\nu(\{y_i\})$.
Let $W(i,j)=K(y_i,y_j)$ and $S=[W]$. The coordinate functions
are orthonormal, have mean zero and are eigenfunctions of $W$ with
eigenvalues
$\Sigma_{jj}/\sqrt r$. On their orthogonal complement $W$ vanishes, proving (i).

Since the support spans $\R^r$, no two rows of $S$ are equal.
Also, $(J+S)/2$ has no zero row, since its weighted row sums are
$1/2$. Its weighted operator acts as $1/2$ on the constants and as $W/2$ on their orthogonal complement. Since the
weights are positive, its ordinary rank is $r+1$. Applying the bound of Haemers and
Peeters~\cite{hp} to this symmetric $(0,1)$-matrix with distinct
nonzero rows, we obtain $m=O(2^{r/2})$.

Assign each $x_i$ to a nearest support point, breaking ties arbitrarily.
The class proportions tend to $\pi_1,\ldots,\pi_m$ since the boundaries
between the nearest-point regions have $\nu$-measure zero.
By weak convergence, the mean squared distance to the support
tends to zero. Since $K$ is Lipschitz on bounded sets, we may replace each
$x_i$ in \eqref{approx} by its assigned point without changing the
estimate. Each disagreement between signs contributes four to
the sum, which proves (ii).

Conversely, let $C_n$ be the matrix obtained by copying the entries
of $(J+S)/2$ on all pairs of classes, including the diagonal.
The nonzero eigenvalues of $C_n/n$ coincide with the nonzero
eigenvalues of the weighted matrix of $(J+S)/2$ with the class
proportions as weights. These proportions
tend to $\pi_i$. By (i) the limiting operator has eigenvalue $1/2$ on
the constants and $r$ other nonzero singular values equal to
$1/(2\sqrt r)$. By (ii), $C_n$ and $A_n$ differ in at most $n$
diagonal entries and $o(n^2)$ other entries. Hence
$\|C_n-A_n\|_F=o(n)$, proving the converse.
\end{proof}

If we only need one graph sequence attaining the bound, we can
reduce the number of parts further. The argument uses the signs of
the $r$ nonzero eigenvalues.

\begin{corollary}\label{criterion}
For $r\ge1$, we have $c_{r+1}^*=1/(2\sqrt r)$ if and only if there
is a centered sign kernel as in Theorem~\ref{structure}{\rm (i)}
on at most $r+\lfloor r^2/4\rfloor+1$ points.
\end{corollary}
\begin{proof}
For necessity, take graphs attaining $M_{r+1}(n)$. By the limit
formula of Nikiforov~\cite{nik}, these graphs satisfy the hypothesis
of Theorem~\ref{structure}. We use the notation of its proof. For every support point $x$,
$$
 1=\int K(x,y)^2\,d\nu(y)=\frac{\|x\|^2}{r}.
$$
Let $\Gamma_x=xx^\T-I_r$. Since $(x^\T \Sigma y)^2=r$ for all support points
$x,y$, we obtain
$$
 \tr(\Gamma_x \Sigma \Gamma_y \Sigma)=(x^\T \Sigma y)^2-\|x\|^2-\|y\|^2+r=0.
$$
Write $\Sigma=\diag(I_p,-I_q)$ after reordering the coordinates, where
$p+q=r$. For every matrix $\Gamma$ in the span of the $\Gamma_x$ we have
$\tr(\Gamma\Sigma\Gamma\Sigma)=0$. If the $p\times q$ off-diagonal block of $\Gamma$ is zero,
then $\Gamma\Sigma=\Sigma\Gamma$, so $\|\Gamma\|_F^2=\tr(\Gamma\Sigma\Gamma\Sigma)=0$. Thus projection onto
this block is injective on the span, which has dimension at most $pq$.

Since $\int (x,\Gamma_x)\,d\nu(x)=(0,0)$, by Carath\'eodory's theorem
we can preserve the first and second moments using at most
$r+pq+1\le r+\lfloor r^2/4\rfloor+1$ support points.
With the new weights, the coordinate functions remain orthonormal
and have mean zero. Hence the restriction of $K$ has the required
properties. Conversely, take blow-ups with class proportions tending
to the given weights and apply Theorem~\ref{structure}.
\end{proof}

For $r=3$, the modified Hadamard matrix in the proof of
Theorem~\ref{main} has mass $7/4$. In fact,
$$
 \frac27\le c_4^*<\frac1{2\sqrt3}.
$$
The lower bound follows from \eqref{center} and Lemma~\ref{round}.
For the strict inequality, suppose $c_4^*=1/(2\sqrt3)$ and take $r=3$ in the proof of Corollary~\ref{criterion}.
We only need to preserve the second moment here, since the sign
matrix sought for a contradiction need not have zero row sums.
Since $pq\le2$, by applying Carath\'eodory's theorem to the
$\Gamma_x$ alone we obtain $\sum_i\omega_i y_i y_i^\T=I_3$ for
at most three support points, relabelled $y_i$, with positive
weights $\omega_i$ of sum one. By rank there are exactly three.
Let $\Phi$ have columns $\sqrt{\omega_i}y_i$. Since $\Phi\Phi^\T=I_3$,
the matrix $\Phi$ is orthogonal. Thus $\omega_i=1/3$ for each $i$,
as $\|y_i\|^2=3$. The sign matrix
$(K(y_i,y_j))_{i,j=1}^3=\sqrt3\,\Phi^\T\Sigma\Phi$ belongs to
$\Sr_3$, contrary to $\Sr_3=\varnothing$.

\section{Proof of Theorem~\ref{matrix}}\label{sec:matrix}

To keep the order linear in the rank, we shall assign signs on
overlapping intervals using only a bounded number of copies of
each point. We first treat intervals of the same length.

\begin{lemma}\label{signs}
Fix $\alpha>0$. Consider cyclic intervals of length $a$ with distinct
starts in a cyclically ordered set $X$ of size $m$, where $4\mid a$
and $\alpha m\le a\le m/2$. We can partition the intervals into
$O_\alpha(1)$ families so that within each family we can assign to
the intervals $I$ pairwise orthogonal functions $g_I$ on the uniform
space $X\times\{1,2\}$ with $|g_I(x,z)|=\one_I(x)$.
\end{lemma}
\begin{proof}
It suffices to consider large $m$, since otherwise we may use
singleton families. Let $b$ be the largest power of two at most
$a/4$. Divide the starting points into groups by partitioning $X$
into $\lceil m/b\rceil$ consecutive intervals of length at most $b$.
Since $b>a/8$, there are at most $\lceil 8/\alpha\rceil$ groups.

For one group, number the points cyclically from $0$ so that its
starts $s$ satisfy $0\le s<b$. The intervals $I_s=[s,s+a)$ do not
wrap around, since $a+b\le m$. On their common subinterval $[b,a)$
use distinct orthogonal sign vectors, the same on both copies.
Indeed, by de Launey and Levin~\cite{dll}, for every sufficiently large
multiple $d$ of four there are at least $\lfloor d/3\rfloor$
orthogonal sign vectors of length $d$. Here $4\mid(a-b)$ and
$a-b\ge3b$, and we have at most $b$ starts in the group.

Delete $[b,a)$ and concatenate $[0,b)$ and $[a,a+b)$ in that order.
The remaining part of $I_s$ now occupies $[s,s+b)$. Use the same
Golay complementary pair~\cite{golay} for every start $s$, placing
$u_j,v_j$ on the two copies of position $s+j$ for $0\le j<b$.
These signs satisfy
$$
 \sum_{j=0}^{b-1-t}(u_j u_{j+t}+v_j v_{j+t})=0
 \qquad(1\le t<b).
$$
Starting with $u=v=(1)$, we obtain such a pair by repeatedly
replacing $u,v$ by the concatenations $(u,v)$ and $(u,-v)$.
Indeed, the terms crossing the join cancel and the other terms
give twice the previous sum, or zero if the shift is at least the
previous length. For distinct starts $s,s'$ we apply the identity
with $t=|s-s'|$. Thus the two parts left after deleting $[b,a)$
contribute zero to the inner product. Set each function to zero
outside its interval.
\end{proof}

\begin{proof}[Proof of Theorem~\ref{matrix}]
By Nikiforov~\cite{nik}, it suffices to treat even $r$.
We use the orthogonal pairs of Lemma~\ref{extend} with the basis
supported on the two halves in Lemma~\ref{had}. We choose the masses
in rational proportions to avoid rounding.

Write $r=2p$ with $p\ge32$ and let $L=\sqrt{2p}$. We shall write
$p=h_1+\cdots+h_\ell$ and partition a set $\Omega$ of mass $L$
into blocks $\Omega_1,\ldots,\Omega_\ell$ of respective masses $w_i=2h_i/L$.
Thus $w_iL/2=h_i$. For every $i$ we require
\begin{equation}\label{sizes}
 8\le h_i\le14,\qquad w_i\le4 .
\end{equation}
Indeed, $w_i\le28/8<4$ when $8\le h_i\le14$, and
$\sum_i w_i=L$.

If $p$ is even, set $g=0$ and write $p$ as a sum of even integers between $8$ and
$14$. This is possible for every even integer at least $8$, by first
using copies of $8$ and adding the remainder to one copy. If $p=33$,
use three summands equal to $11$. For odd $p\ge35$, let $g$ be the larger of
$3$ and the largest odd integer at most $p/18$. If $g=3$, then
$p-9g\ge8$, and if $g>3$, then $9g\le p/2$.
Take $g$ summands equal to
$9$ and write the even remainder as above. For odd $p$ we thus have
$g\ge3$ odd summands of a common value $h_*$, where $(g,h_*)=(3,11)$
for $p=33$ and $h_*=9$ otherwise. In either case
\begin{equation}\label{oddmass}
 (g-1)h_*^2\ge p.
\end{equation}
For $p=33$ this holds directly. Otherwise $p<18(g+2)\le81(g-1)$.
Place the odd summands first and the even ones last. At most one
even summand differs from eight.

Divide each $\Omega_i$ into $16$ classes of equal mass. By
Lemma~\ref{had}, we may group these classes into two halves
$\Omega_i^+$ and $\Omega_i^-$, each consisting of eight classes. On
$\Omega_i\times \Omega_i$ we use the matrix $M$ on the $16$ classes.
It remains to fill the rectangles between distinct sets. We
write $x\to y$ if we use $x$ as the first coordinate and $y$ as the
second coordinate of a rectangular block. The transposed entry is
then also determined.

If at least one of $h_i,h_j$ is even and $i<j$, direct the pairs
between $\Omega_i$ and $\Omega_j$ from $\Omega_i$ to $\Omega_j$ on equal signs of the
halves and from $\Omega_j$ to $\Omega_i$ on opposite signs. Thus a fixed half
of either set receives pairs from one half of the other set. If $g>0$, orient
the complete graph on the $g$ odd blocks so that each has $(g-1)/2$ incoming and $(g-1)/2$
outgoing edges. Use the cyclic order of their indices
and direct each set towards the next $(g-1)/2$ sets. Direct every
pair of points in two such sets according to this orientation.

For $\eta\in\{+,-\}$ let $N_i^\eta$ consist of all $x$ outside $\Omega_i$
such that $x\to y$ for $y\in \Omega_i^\eta$. By our choice of directions, this condition is independent of $y$
in the given half. We have
$\mu(N_i^\eta)=(L-w_i)/2$.
Indeed, every set paired by the first rule contributes half its mass.
Under the second rule, exactly half of the other odd sets contribute
their full mass, and these sets have equal masses.

If $h_i$ is odd, the intersection $N_i^+\cap N_i^-$ has mass
$(g-1)w_i/2\ge1/w_i$ by \eqref{oddmass}. Choose a subset $N_i^0$ of
this intersection of mass $1/w_i$, splitting points as necessary.
Use the whole rectangle $N_i^0\times \Omega_i$ for the function that will be
supported on all of $\Omega_i$. For even $h_i$ set $N_i^0=\varnothing$.
Write $\iota_i=1$ if $h_i$ is odd and $\iota_i=0$ otherwise.
The remaining source sets, denoted by $C_i^\eta=N_i^\eta\setminus N_i^0$,
have masses
\begin{equation}\label{source}
 \mu(C_i^\eta)=\frac{L-w_i}{2}-\frac{\iota_i}{w_i}.
\end{equation}
The rectangles $N_i^0\times \Omega_i$ and $C_i^\eta\times \Omega_i^\eta$,
together with their transposes, now partition all pairs in different
sets. In particular, although two source sets may intersect, no
entry is assigned twice.

By Lemma~\ref{had}, take four orthonormal functions on each half,
each with constant
absolute value $\sqrt{2/w_i}$ there and zero elsewhere.
For each of these eight functions $u$, let $v_u=Mu/4$, using
ordinary multiplication on the $16$ class values. By \eqref{pair} we have
$M=(w_i/4)\sum_u(uv_u^\T+v_u u^\T)$ on $\Omega_i\times \Omega_i$.
We refer to these eight functions $u$ as the original functions on
$\Omega_i$.

Let $q_i=(h_i-\iota_i)/2\ge4$. On each half add $q_i-4$
functions of the same absolute value and support, using orthonormal
signs of mean zero on a new coordinate. If $\iota_i=1$, also add
one function of constant absolute value $1/\sqrt{w_i}$ on $\Omega_i$,
using a further independent sign of mean zero. We now have $h_i$
orthonormal functions on $\Omega_i$. Each added function is orthogonal
to the original functions and the corresponding $v_u$. By \eqref{sizes},
we need at most three additional functions on either half. Thus a
uniform coordinate on four points and one independent sign suffice.

For each of the $h_i$ functions $u$, we now choose a set $P_u$ outside
$\Omega_i$. If $h_i$ is odd, take $P_u=N_i^0$ for the function supported on
all of $\Omega_i$.
For the $q_i$ functions on $\Omega_i^\eta$, partition $C_i^\eta$ into
the following sets $P_u$. Take mass
$(2/w_i)(1-w_i^2/16)$ for each of the four functions from
Lemma~\ref{had} and mass $2/w_i$ for each of the remaining ones.
All masses are nonnegative. By \eqref{source} their sum is
$$
 \frac{2}{w_i}\left(q_i-\frac{w_i^2}{4}\right)
 =\frac{L-w_i}{2}-\frac{\iota_i}{w_i}=\mu(C_i^\eta).
$$

We now realize all the partitions with equally weighted points.
We need pairwise orthogonal functions $\xi_u$ with $|\xi_u|=\one_{P_u}$.
We shall use the same auxiliary coordinates for all blocks.

After dividing masses by $L$, we have
$$
 \frac{w_i}{L}=\frac{h_i}{p},\qquad
 \frac{1}{w_iL}=\frac{1}{2h_i},\qquad
 \frac2{w_iL}\left(1-\frac{w_i^2}{16}\right)
 =\frac1{h_i}-\frac{h_i}{8p}.
$$
Fix a common multiple $d_0$ of $144$ and all $2h$ with $8\le h\le14$.
Choose it beyond the thresholds in Lemma~\ref{signs} for $\alpha=1/12$
and in the bound of de Launey and Levin~\cite{dll}, independently of $p$.
Take $d_0p$ equal units, with $d_0h_i/16$ units in each class of $\Omega_i$.
All prescribed masses are integral numbers of units.

Besides the two local coordinates, adjoin an independent uniform
coordinate on four points for the partitions. For $p<54$ choose all
parts as unions of units. For $p\ge54$ we have $q_i=4$ whenever
$h_i=8$ or $9$, so the four prescribed masses on each half are equal.
Partition each such $C_i^\eta$ by the four values of this coordinate.
For the exceptional even block, if any, use unions of units.

Fix a value of the partition coordinate and take two copies of each
unit. We first treat $p\ge54$. For $h_i=8$ or $9$ just one function
on each half now uses $C_i^\eta$.

For the targets with $h_i=8$, order all the units cyclically, first
the $+$ halves in index order and then the $-$ halves in index order. The sources for $\Omega_i^\eta$ are the halves of sign $\eta$
in earlier blocks and those of opposite sign in later blocks.
Thus $C_i^\eta$ is a cyclic interval of length $d_0(p-8)/2$ ending
just before $\Omega_i^\eta$. These intervals have distinct ends and
hence distinct starts.

If $p$ is odd, then $18g\le p<18(g+2)$ and all odd blocks
have $h_i=9$. Order their $9d_0g$ units cyclically by block index.
For each such target the incoming odd blocks form the interval of
$(g-1)/2$ blocks immediately preceding it. Take its first $d_0p/18$
units for $N_i^0$. By \eqref{oddmass} there are enough units, and
their mass is $1/w_i$. The remaining interval is the odd part of
both $C_i^+$ and $C_i^-$. Keep the intervals for $N_i^0$, $C_i^+$
and $C_i^-$ in three separate collections. Within each collection
the starts are distinct. The two interval lengths as fractions of
$9d_0g$ are
$$
 \rho=\frac{p}{162g}\qquad\text{and}\qquad \frac{g-1}{2g}-\rho .
$$
Both lie in $[1/12,1/2]$, since $g\ge3$ and $1/9\le\rho<5/27$.

All interval lengths are divisible by four since $144\mid d_0$.
Apply Lemma~\ref{signs} with $\alpha=1/12$ to each of the at most
four collections, using the same two copies of each unit.
The cyclic sets have size at least $d_0$, so by the proof of the
lemma we may use at most $96$ families per collection.
For the even part of $C_i^\eta$ of an odd target we need the entire
list of even halves of sign opposite to $\eta$. Its length
$d_0(p-9g)/2\ge d_0p/4$ is divisible by four and at least $3g$.
For each sign separately use $g$ orthogonal sign vectors on this
list by de Launey and Levin~\cite{dll}, repeating them on both copies.

For the exceptional block use each indicator $\one_{P_u}$ in a
separate family. Thus we have at most $4\cdot96+2+14=400$ families.
For $p<54$ simply use the $p$ indicators $\one_{P_u}$, each in its
own family. In either case let $\psi_{u,j}$ be the function assigned
to the piece of $P_u$ in family $j$, extended by zero. Set
$\psi_{u,j}=0$ if there is no such piece.

Choose distinct nonconstant columns $\chi_j$ of $H_{512}$ on one
further uniform coordinate and let $\xi_u=\sum_j\psi_{u,j}\chi_j$.
For fixed $u$ the pieces partition $P_u$, so $|\xi_u|=\one_{P_u}$.
With the partition coordinate fixed, for $u\ne u'$ we have
$$
 \langle\xi_u,\xi_{u'}\rangle
 =\sum_j\langle\psi_{u,j},\psi_{u',j}\rangle=0 .
$$
Indeed, we use orthogonality of the columns for the first equality
and orthogonality within each family for the second. Averaging over
the four values of the partition coordinate proves the claim.

Extend the functions $u,v_u$ by zero off their own blocks. Write
$\operatorname{supp}u=\{x\in\Omega:u(x)\ne0\}$ and
$s_u=\mu(\operatorname{supp}u)$. Define
$$
 z_u=\sqrt{s_u}\,\xi_u,\qquad
 f_u=\begin{cases}
 z_u+(w_i/4)v_u,&\text{if $u$ is one of the original functions on $\Omega_i$},\\
 z_u,&\text{otherwise}.
 \end{cases}
$$
The $z_u$ are pairwise orthogonal even when the sets $P_u$ overlap.
Each $\chi_j$ has mean zero in the last coordinate, on which no $u$
or $v_u$ depends. Hence every $z_u$ is orthogonal to all these
functions. We have $\|z_u\|^2=s_u\mu(P_u)=1-w_i^2/16$ for the original
eight functions on $\Omega_i$ and $\|z_u\|^2=1$ otherwise.
Thus the $2p$ functions $u,f_u$ form an orthonormal family.

Consider the symmetric kernel
$$
 W=\sum_u \big(u f_u^\T+f_u u^\T\big).
$$
By \eqref{pair}, $W$ agrees with $M$ on each $\Omega_i\times \Omega_i$.
For $x\in P_u$ and $y\in\operatorname{supp}u$ we have
$W(x,y)=z_u(x)u(y)\in\{-1,1\}$ since $|u(y)|=1/\sqrt{s_u}$.
By the partition of pairs in distinct sets, we have now checked every
entry of $W$. For every $u$ we have $Wu=f_u$ and $Wf_u=u$. On the orthogonal
complement of these $2p$ functions, $W$ vanishes. Thus its nonzero eigenvalues are $p$ copies of each
of $1$ and $-1$.

We split each of the $d_0p$ units using five coordinates of orders
$4,2,4,2,512$. By \eqref{center} we double the number of points
to obtain a centered kernel $W'$ on $N=2^{16}d_0p=O(r)$ points
of mass $L/N$. Hence $[W']$ has zero row sums. Since
$\widehat{W'}=(L/N)[W']$, the only nonzero eigenvalues of $[W']$
are $N/L$ and $-N/L$, each with multiplicity $p$.
\end{proof}

\paragraph*{Acknowledgements.}
This work was supported by the National Natural Science Foundation
of China (Nos.~12371348 and 12201258) and the High-Quality Science
and Technology Cultivation Project of Jiangsu Normal University
(No.~JSNUGZL2026069).

\paragraph*{Declaration of competing interest.}
The author declares no competing interests.

\paragraph*{Declaration of generative AI and AI-assisted technologies.}
The author used \mbox{ChatGPT} (OpenAI) to develop the constructions and
proofs, search the literature, check matrix identities and numerical
examples, and draft and revise the manuscript. The author takes full
responsibility for the mathematical arguments, references and final text.


\begingroup
\small
\begin{thebibliography}{99}
\setlength{\itemsep}{1.5pt}\setlength{\parskip}{0pt}
\bibitem{ajm}
B. Alexeev, J. Jasper and D.G. Mixon,
Asymptotically optimal approximate Hadamard matrices,
Bull. Lond. Math. Soc. 58 (2026) e70525.

\bibitem{bvh}
A.S. Bandeira and R. van Handel,
Sharp nonasymptotic bounds on the norm of random matrices with independent entries,
Ann. Probab. 44 (2016) 2479--2506.

\bibitem{dll}
W. de Launey and D.A. Levin,
A Fourier-analytic approach to counting partial Hadamard matrices,
Cryptogr. Commun. 2 (2010) 307--334.

\bibitem{golay}
M.J.E. Golay, Complementary series,
IRE Trans. Inform. Theory 7 (1961) 82--87.

\bibitem{hp}
W.H. Haemers and M.J.P. Peeters,
The maximum order of reduced square $(0,1)$-matrices with a given rank,
Electron. J. Linear Algebra 24 (2012) 3--6.

\bibitem{hong}
Y. Hong, Bounds of eigenvalues of graphs,
Discrete Math. 123 (1993) 65--74.

\bibitem{khar}
H. Kharaghani, New class of weighing matrices,
Ars Combin. 19 (1985) 69--72.

\bibitem{kol}
A. Kolpakov, Hadamard orders in short intervals,
\href{https://hexagonmath.org/2612.00445v3}{Hexagon 2612.00445v3} (2026).

\bibitem{lu}
L. Lu, Finite-step realizations of extremal graphon eigenvalues,
\mbox{arXiv:2612.22504} (2026).

\bibitem{fan}
V. Nikiforov, On the sum of $k$ largest singular values of graphs and matrices,
Linear Algebra Appl. 435 (2011) 2394--2401.

\bibitem{nik}
V. Nikiforov, Extrema of graph eigenvalues,
Linear Algebra Appl. 482 (2015) 158--190.

\bibitem{survey}
V. Nikiforov, Beyond graph energy: Norms of graphs and matrices,
Linear Algebra Appl. 506 (2016) 82--138.

\bibitem{paley}
R.E.A.C. Paley, On orthogonal matrices,
J. Math. Phys. 12 (1933) 311--320.

\bibitem{stw}
V. Sivashankar, Q. Tang and T. Wakhare,
Graph eigenvalues and projection constants, \mbox{arXiv:2608.02429} (2026).

\bibitem{tang}
Q. Tang, A sharp upper bound on the third adjacency eigenvalue of a graph,
\mbox{arXiv:2603.21181} (2026).

\bibitem{young}
C. Young, An asymptotic form of the Hadamard conjecture,
\mbox{arXiv:2612.12372v1} (2026).
\end{thebibliography}
\endgroup
\end{document}